\documentclass[a4paper,12pt,reqno]{amsart}
\usepackage{amsfonts}
\usepackage{amsmath}
\usepackage{amssymb}
\usepackage[a4paper]{geometry}
\usepackage{mathrsfs}
\usepackage{csquotes}
\usepackage{enumitem}
\usepackage{dirtytalk}
\usepackage{comment}
\usepackage{nccmath}
\usepackage{pgfplots}
\pgfplotsset{compat=1.17}
\usepackage{needspace}
\usepackage{breakcites}

\usepackage[colorlinks]{hyperref}
\usepackage[symbol]{footmisc}

\numberwithin{equation}{section}
\theoremstyle{plain}
\newtheorem{thm}{Theorem}[section]

\newtheorem{cor}[thm]{Corollary}
\newtheorem{lem}[thm]{Lemma}

\theoremstyle{definition}

\newcommand{\Rn}{\mathbb R^{n}}

\newcommand\norm[1]{\left\lVert#1\right\rVert}

\def\e[#1]{{\textrm{e}}^{#1}}

\allowdisplaybreaks[1]

\newcommand{\Sob}{\dot W^{1,p}(\Rn)}
\newcommand{\M}{\mathcal M}
\newcommand{\E}{\mathcal E}
\newcommand{\D}{\mathcal D}
\newcommand{\C}{\mathcal C}
\newcommand{\A}{\mathcal A}
\newcommand{\cloc}{c_{\mathrm{loc}}}
\newcommand{\cdg}{c_{\mathrm{deg}}(p)}
\newcommand{\ip}[2]{\left\langle #1,#2\right\rangle}

\begin{document}

\title[Sharp local gradient stability for the Sobolev inequality]
{Optimal stability constant near the optimizers for the $L^p$-Sobolev inequality}

\author[N. Yessirkegenov]{Nurgissa Yessirkegenov}
\address{
  Nurgissa Yessirkegenov:
  \endgraf
  KIMEP University, Almaty, Kazakhstan
     \endgraf
  {\it E-mail address} {\rm nurgissa.yessirkegenov@gmail.com}
  }

  \author[A. Zhangirbayev]{Amir Zhangirbayev}
\address{
  Amir Zhangirbayev:
 \endgraf
   SDU University, Kaskelen, Kazakhstan
  \endgraf
  and 
  \endgraf
  Institute of Mathematics and Mathematical Modeling, Kazakhstan
   \endgraf
  {\it E-mail address} {\rm
amir.zhangirbayev@gmail.com}
  }

\thanks{This research is funded by the Committee of Science of the Ministry of Science and Higher Education of the Republic of Kazakhstan (Grant No. AP23490970).}


\begin{abstract}
In this paper, we determine the best local constant in the sharp gradient stability of the
$L^p$-Sobolev inequality for $2<p<n$. Let $S_{n,p}$ be the sharp Sobolev constant and let
$\M$ be the manifold of optimizers. We show that the best constant $c$ in
\begin{align*}
\norm{\nabla u}_{L^p(\Rn)}^p-S_{n,p}^p\norm{u}_{L^{p^*}(\Rn)}^p
\geq c\inf_{V\in\M}\norm{\nabla(u-V)}_{L^p(\Rn)}^p
\end{align*}
for functions close to $\M$ is
\begin{align*}
\cloc=\cdg=(p-1)(1+r_0)^{2-p},
\end{align*}
where $r_0>1$ is the unique root of $r_0^{p-1}-(p-1)r_0-(p-2)=0$ and $\cdg$ is the best
constant in the convexity inequality
\begin{align*}
|\xi+\eta|^p\geq|\xi|^p+p|\xi|^{p-2}\xi\cdot\eta+\cdg|\eta|^p
\end{align*}
for all $\xi,\eta\in\Rn$. Unlike the Bianchi-Egnell local constant $4/(n+4)$ for $p=2$, the
best local constant, for $p>2$, does not depend on the dimension, and it is discontinuous at
$p=2$.
Together with a recent upper bound of Zhou and Zou \cite{zhou2026gradient}, this shows that the best global constant is
strictly smaller than the best local one in large dimensions.
\end{abstract}

\maketitle

\section{Introduction}\label{sec introduction}

For $1<p<n$, let $p^*:=np/(n-p)$. The sharp $L^p$-Sobolev inequality states that
\begin{align}\label{eq sobolev}
\norm{\nabla u}_{L^{p}(\Rn)}\geq S_{n,p}\norm{u}_{L^{p^*}(\Rn)}
\end{align}
for every $u$ in the homogeneous Sobolev space $\Sob$, where $S_{n,p}>0$ is the optimal
constant. The value of $S_{n,p}$ and the optimizers were found by Aubin \cite{aubin1976problemes} and
Talenti \cite{talenti1976best}; see also the mass transportation approach of Cordero-Erausquin,
Nazaret and Villani \cite{cordero2004mass}. Up to multiplication, translation and dilation, there
is only one optimizer, so the nonzero optimizers form a manifold $\M$ of dimension $n+2$.

The question of stability goes back to Brezis and Lieb \cite{brezis1985sobolev}: if the two sides
of \eqref{eq sobolev} almost coincide, must $u$ be close to $\M$? For $p=2$ and $n\geq3$,
Bianchi and Egnell \cite{bianchi1991note} gave an answer to this question. They
proved that there is a constant $c>0$, depending only on $n$, such that
\begin{align}\label{eq bianchi egnell}
\norm{\nabla u}_{L^2(\Rn)}^2-S_{n,2}^2\norm{u}_{L^{2^*}(\Rn)}^2
\geq c\inf_{V\in\M}\norm{\nabla(u-V)}_{L^2(\Rn)}^2
\end{align}
for every $u\in\dot W^{1,2}(\Rn)$.
Their proof has two steps. Near $\M$, the inequality follows from the spectral analysis of the
linearized operator at an optimizer. Away from $\M$, it follows by contradiction from the
concentration-compactness principle of Lions \cite{lions1985concentration}. The first step
gives an explicit constant, while the second one does not.

This distinction leads to two different constants. The best constant in
\eqref{eq bianchi egnell} is the global one, which we denote by $c_{\mathrm{glob}}^{\mathrm{BE}}(n)$, and its value restricted to functions approaching
$\M$ is the local one. By \cite[Lemma~1]{bianchi1991note}, the best local constant is
\begin{align}\label{eq be local constant}
c_{\mathrm{loc}}^{\mathrm{BE}}(n)=\frac{4}{n+4},
\end{align}
see also \cite[Proposition~2]{chen2013remainder} and \cite{frank2023sharp}. It is determined by
the second and the third eigenvalues of the linearized problem at an optimizer, which correspond
to spherical harmonics of degree one and two after stereographic projection. K\"onig \cite{konig2023sharp} proved that $c_{\mathrm{glob}}^{\mathrm{BE}}(n)$ is strictly
smaller than \eqref{eq be local constant}, and later that it is attained
\cite{konig2025stability}. Dolbeault, Esteban, Figalli, Frank and Loss
\cite{dolbeault2025sharp} showed that
\begin{align}\label{eq deffl}
c_{\mathrm{glob}}^{\mathrm{BE}}(n)\geq\frac{\beta}{n}
\end{align}
for an explicit constant $\beta>0$ independent of $n$. The dependence on the dimension in
\eqref{eq deffl} is optimal. The exact value of
$c_{\mathrm{glob}}^{\mathrm{BE}}(n)$ is still unknown.

For $p\neq2$, the space $\Sob$ has no Hilbert structure and the linearized operator at an
optimizer is degenerate or singular, so the method of \cite{bianchi1991note} does not apply
directly. Nearly two decades after \cite{bianchi1991note}, Cianchi, Fusco, Maggi and Pratelli
\cite{cianchi2009sharp} obtained a stability estimate for every $1<p<n$, in which the distance to
$\M$ is measured in $L^{p^*}(\Rn)$, using symmetrization techniques and optimal transport. They proved that
\begin{align*}
\frac{\norm{\nabla u}_{L^{p}(\Rn)}}{\norm{u}_{L^{p^*}(\Rn)}}-S_{n,p}
\geq c\inf_{V\in\M}\left(\frac{\norm{u-V}_{L^{p^*}(\Rn)}}
{\norm{u}_{L^{p^*}(\Rn)}}\right)^{\alpha}
\end{align*}
for every $u\in\Sob\setminus\{0\}$, with the explicit exponent
\begin{align*}
\alpha=\left[p^*\left(3+4p-\frac{3p+1}{n}\right)\right]^2.
\end{align*}
While the exponent was not optimal, this gave the first stability result covering the whole
range of $p$. Then,
Figalli and Neumayer \cite{figalli2019gradient} obtained gradient stability for $2\leq p<n$. They
showed that there exist $c>0$ and an explicit exponent $\zeta>0$, depending only on $n$ and $p$,
such that, for every $u\in\Sob\setminus\{0\}$,
\begin{align*}
\frac{\norm{\nabla u}_{L^{p}(\Rn)}^p-S_{n,p}^p\norm{u}_{L^{p^*}(\Rn)}^p}
{\norm{\nabla u}_{L^{p}(\Rn)}^p}
\geq c\inf_{V\in\M}\left(\frac{\norm{\nabla(u-V)}_{L^{p}(\Rn)}}{\norm{\nabla u}_{L^{p}(\Rn)}}\right)^{\zeta}.
\end{align*}
The main difficulty for $p>2$ is that the second variation of the deficit at an optimizer $V$ is
a quadratic form with the degenerate weight $|\nabla V|^{p-2}$, which vanishes at the center of
$V$. The weighted $L^2$ distance coming from this form is not comparable to the $L^p$ norm of the
gradient, so the higher order terms in the expansion of Bianchi and Egnell cannot be absorbed.
Figalli and Neumayer overcame this by proving two different expansions of the deficit. One of
them is effective when the weighted quadratic form dominates, and the other one when
$\norm{\nabla(u-V)}_{L^{p}(\Rn)}^p$ dominates. The intermediate regime is treated by
interpolating between $u$ and $V$, and the $L^{p^*}$ stability of \cite{cianchi2009sharp} is then
used to reach the gradient distance. A key ingredient of their work is the spectral analysis of
the linearized operator
\begin{align*}
L_Vw:=-V^{2-p^*}\operatorname{div}\left(\A(\nabla V)\nabla w\right)
\end{align*}
on $L^2(\Rn,V^{p^*-2}\,dx)$, where $\A$ is the derivative of $\xi\mapsto|\xi|^{p-2}\xi$. Using a
compact embedding of the corresponding weighted Sobolev space, they showed that the spectrum of $L_V$ is discrete. They also showed that its first two distinct eigenvalues are $(p-1)S_{n,p}^p$ and $(p^*-1)S_{n,p}^p$, and
that the third eigenvalue is strictly larger. This spectral gap plays the role of the gap
between spherical harmonics of degree one and two for $p=2$.

Despite the fact that the exponent $\zeta$ was not optimal, they brought important tools for the analysis of the $p>2$ case. After, Neumayer \cite{neumayer2020note} extended gradient
stability to the whole range $1<p<n$, and Figalli and Zhang \cite{figalli2022sharp} then found the
optimal exponent:
\begin{align}\label{eq figalli zhang}
\frac{\norm{\nabla u}_{L^{p}(\Rn)}}{\norm{u}_{L^{p^*}(\Rn)}}-S_{n,p}
\geq c\inf_{V\in\M}\left(\frac{\norm{\nabla(u-V)}_{L^{p}(\Rn)}}
{\norm{\nabla u}_{L^{p}(\Rn)}}\right)^{\max\{2,p\}}
\end{align}
for every $u\in\Sob\setminus\{0\}$, and the exponent $\max\{2,p\}$ cannot be improved. Once the
exponent is known, the next question concerns the constant. Very recently, Zhou and Zou
\cite{zhou2026gradient} extended the result of \cite{dolbeault2025sharp} from $p=2$ to all $p>1$. In particular, they proved
\begin{align}\label{eq zhou zou}
\frac{\norm{\nabla u}_{L^{p}(\Rn)}^p-S_{n,p}^p\norm{u}_{L^{p^*}(\Rn)}^p}
{\norm{\nabla u}_{L^{p}(\Rn)}^p}
\geq c(n,p)\inf_{V\in\M}\left(\frac{\norm{\nabla(u-V)}_{L^{p}(\Rn)}}
{\norm{\nabla u}_{L^{p}(\Rn)}}\right)^{\max\{2,p\}},
\end{align}
where the best global constant $c(n,p)$ can be bounded as follows: for every $p>1$, there is a
constant $c_p>0$, depending only on $p$, such that
\begin{align*}
\frac{c_p}{n}\leq c(n,p)\leq2^{\max\{2,p\}/p}\left(1-2^{-p/n}\right)
\qquad\text{for every integer }n>p.
\end{align*}
Their proof follows
the local-to-global approach of \cite{dolbeault2025sharp}. The local part is an estimate for
nonnegative functions with a coefficient of order $n^{-1}$, valid in a neighborhood of $\M$ whose
size does not depend on $n$. The constants in \cite{zhou2026gradient} are explicit, but they are not claimed to be
sharp, and, to our knowledge, the exact value of the best local constant has not been found for
any $p>2$.

In our previous paper \cite{yessirkegenov2026best}, we studied the same question for the
$L^p$-Poincar\'e inequality on a bounded domain $\Omega$. That problem keeps the nonlinear
structure of the $p$-Laplacian, while its optimizers form a single line and the relevant
embeddings are compact. We showed that, for $p>2$, the best local constant equals the sharp
constant in a pointwise convexity inequality and, in particular, does not depend on $\Omega$. For
the upper bound, we constructed perturbations of the first eigenfunction whose gradient equals
the extremal configuration of the convexity inequality on a thin strip between two level sets
and vanishes elsewhere, so that the gradient part of the deficit attains the sharp constant while
the remaining scalar part is of higher order. For the lower bound, we argued by contradiction
with perturbations orthogonal to the first eigenfunction. A refinement of the convexity
inequality for small perturbations produced an additional quadratic term, and a compact
embedding of Fleckinger-Pell\'e and Tak\'a\v{c} \cite{fleckinger2002improved} led to equality in
a weighted spectral inequality, which is incompatible with the orthogonality condition. The
aim of the present paper is to show that the same answer holds for the $L^p$-Sobolev inequality.

Let us now fix the setting. Throughout the paper, we assume that $2<p<n$ and write
\begin{align*}
q:=p^*=\frac{np}{n-p}.
\end{align*}
We denote by $\Sob$ the completion of $C_c^\infty(\Rn)$ with respect to the norm
$\norm{\nabla u}_{L^{p}(\Rn)}$. Let
\begin{align*}
U(x):=a_{n,p}\left(1+|x|^{p/(p-1)}\right)^{-(n-p)/p},
\end{align*}
where $a_{n,p}>0$ is chosen so that $\norm{U}_{L^{q}(\Rn)}=1$. For $\lambda>0$ and $y\in\Rn$, we
set
\begin{align*}
U_{\lambda,y}(x):=\lambda^{(n-p)/p}U\left(\lambda(x-y)\right).
\end{align*}
Then
$\norm{\nabla U}_{L^{p}(\Rn)}=S_{n,p}$, and the family of nonzero optimizers of \eqref{eq sobolev} is
\begin{align*}
\M=\left\{bU_{\lambda,y}:b\in\mathbb R\setminus\{0\},
\ \lambda>0,\ y\in\Rn\right\}.
\end{align*}
For $u\in\Sob$, we define the Sobolev
deficit by
\begin{align*}
\E(u):=\norm{\nabla u}_{L^{p}(\Rn)}^p-S_{n,p}^p\norm{u}_{L^{q}(\Rn)}^p
\end{align*}
and the gradient distance to $\M$ by
\begin{align*}
\D(u):=\inf_{V\in\M}\norm{\nabla(u-V)}_{L^{p}(\Rn)}.
\end{align*}
By \eqref{eq sobolev}, we have $\E(u)\geq0$, and $\E(V)=\D(V)=0$ for every $V\in\M$. Since $\M$
is invariant under multiplication by nonzero scalars, for every $b\neq0$ we have
\begin{align*}
\E(bu)=|b|^p\E(u)
\end{align*}
and
\begin{align*}
\D(bu)=|b|\D(u).
\end{align*}
Consequently, the quotient $\E(u)/\D(u)^p$ is unchanged by such multiplication. The best global
constant is
\begin{align}\label{eq global constant}
c_{\mathrm{glob}}
:=\inf_{\substack{u\in\Sob\\ \D(u)>0}}\frac{\E(u)}{\D(u)^p},
\end{align}
and the best local constant is
\begin{align}\label{eq local constant}
\cloc:=
\lim_{\varepsilon\downarrow0}
\inf_{\substack{u\in\Sob,\ \norm{\nabla u}_{L^{p}(\Rn)}=1\\
0<\D(u)<\varepsilon}}
\frac{\E(u)}{\D(u)^p}.
\end{align}
Both constants may depend on $n$ and $p$, but we write in this form for better readability. Clearly, $c_{\mathrm{glob}}\leq\cloc$. By homogeneity, $c_{\mathrm{glob}}$ coincides with
the constant $c(n,p)$ in \eqref{eq zhou zou}. For $p=2$ and $n\geq3$, the same definition
\eqref{eq local constant} gives the Bianchi-Egnell local constant \eqref{eq be local constant}.

Our main result (Theorem~\ref{thm main}) states that, for every $2<p<n$,
\begin{align}\label{eq main formula}
\cloc=\cdg:=(p-1)(1+r_0)^{2-p},
\end{align}
where $r_0>1$ is the unique root of
\begin{align*}
r^{p-1}-(p-1)r-(p-2)=0
\end{align*}
on $(1,\infty)$. The number $\cdg$ is the best constant in the convexity inequality
\begin{align}\label{eq convexity intro}
|\xi+\eta|^p\geq|\xi|^p+p|\xi|^{p-2}\xi\cdot\eta+\cdg|\eta|^p
\qquad\text{for all }\xi,\eta\in\Rn.
\end{align}
The constant $\cdg$ appeared in the work of Lim \cite{lim1991some} and Xu
\cite{xu1991inequalities} on uniformly convex Banach spaces, and its characterization through
$r_0$ can be found in \cite[Lemma~2(c)]{gornicki1993fixed}. Frank and Seiringer
\cite{frank2008non} independently proved the sharp inequality and the explicit form of the constant $\cdg$ and applied it to ground state representations and Hardy
inequalities. The
convexity remainder $\C_p$ was then used by Cazacu, Krej\v{c}i\v{r}\'ik, Lam and Laptev
\cite{cazacu2024hardy} in their study of Hardy inequalities for magnetic $p$-Laplacians, and the
same equation for $r_0$ appears in the work of Huang and Tong \cite[Theorem~6]{huang2025lp}. An alternative proof of \cite[Theorem~6]{huang2025lp} can be found in \cite[Lemma 2.1]{yessirkegenov2026best}. We refer to \cite{yessirkegenov2026stability, yessirkegenov2026explicit} for further references.

Let us remark several interesting features of \eqref{eq main formula}. First, the constant $\cloc$ does not depend on the
dimension. This is in sharp contrast with \eqref{eq be local constant}, which tends to zero as
$n\to\infty$. Moreover, $\cloc\to1$ as $p\downarrow2$, while \eqref{eq be local constant} is
smaller than $1$, so the best local constant is discontinuous at $p=2$
(Corollary~\ref{cor dimension}). Second, the value \eqref{eq main formula} coincides with the
best local constant for the $L^p$-Poincar\'e inequality found in \cite{yessirkegenov2026best}. In
both problems, it is determined by the pointwise convexity of $\xi\mapsto|\xi|^p$, and the
eigenvalues of the linearized operator do not appear in the formula.

The independence of the dimension also has a consequence for the global constant. By the upper
bound of Zhou and Zou \cite{zhou2026gradient}, $c_{\mathrm{glob}}$ is at most a multiple of
$n^{-1}$.
Since $\cloc$ does not depend on $n$, we obtain $c_{\mathrm{glob}}<\cloc$ for all
sufficiently large $n$ (Corollary~\ref{cor global}). This is an analogue of the strict
inequality of K\"onig \cite{konig2023sharp} for $p=2$. In particular, in these dimensions,
normalized minimizing
sequences for $c_{\mathrm{glob}}$ cannot approach $\M$ in the gradient norm.

The skeleton of the proof is, surprisingly, almost the same as that of
\cite{yessirkegenov2026best}. Only the parts that are inherent to the Poincar\'e setting are
replaced with their counterparts in the Sobolev setting. The exact identity for the Poincar\'e
deficit is replaced by the expansion
\begin{align}\label{eq strategy expansion}
\E(U+\varphi)
&=\int_{\Rn}\C_p(\nabla U+\nabla\varphi,\nabla\varphi)\,dx\notag\\
&\quad-S_{n,p}^p\left(\norm{U+\varphi}_{L^{q}(\Rn)}^p-1-p\int_{\Rn}U^{q-1}\varphi\,dx\right),
\end{align}
which follows from the Euler-Lagrange equation \eqref{eq euler lagrange} below. Here, $\C_p$ is
the convexity remainder defined in \eqref{eq convexity remainder} below, and the expression in
parentheses plays the role of the scalar part of the deficit.

In the upper bound, this expression is nonnegative, so it can simply be dropped. The thin strip
between two level sets of the eigenfunction becomes a thin spherical shell
$\{a<U<a+\varepsilon\}$. The only new point is that the distance to $\M$ now involves $n+2$
parameters. To compare it with the size of the perturbation, we use the convergence of almost
optimal parameters (Lemma~\ref{lem optimizer parameters}), which follows the argument in the proof
of \cite[Proposition~4.1]{figalli2019gradient}.

In the lower bound, the expression in parentheses is controlled by concavity of
$t\mapsto t^{p/q}$. Since $q>p$, its higher order part is negligible, which simplifies the
comparison of scales in \cite{yessirkegenov2026best}. The orthogonality to the first
eigenfunction is replaced by orthogonality to the tangent space $T_U\M$, which is obtained from
\cite[Lemma~2.2]{zhou2026gradient} (Lemma~\ref{lem orthogonal optimizer}). The compact embedding
and the weighted spectral inequality of Fleckinger-Pell\'e and Tak\'a\v{c}
\cite{fleckinger2002improved} are replaced by the weighted compact embedding and the spectral gap
of Figalli and Neumayer \cite{figalli2019gradient} (Lemmas~\ref{lem weighted compactness}
and~\ref{lem spectral gap}). Since the second eigenvalue $(q-1)S_{n,p}^p$ corresponds to
translations and dilations, the contradiction now comes from the third eigenvalue
$\Lambda>(q-1)S_{n,p}^p$. Finally, the two expansions and the interpolation step of
\cite{figalli2019gradient} are not needed here, because Lemma~\ref{lem remainder estimates}
combines the $p$th power bound of Lemma~\ref{lem sharp convexity} and the weighted quadratic form
in a single pointwise estimate.

The paper is organized as follows. In Section~\ref{sec preliminaries}, we collect the properties
of the convexity remainder, the optimizers and the weighted spectral problem, and we state the
main results. Section~\ref{sec proofs} contains the proofs of Lemma~\ref{lem optimizer parameters}
and Theorem~\ref{thm main}.

\section{Preliminaries and main results}\label{sec preliminaries}

Throughout this section, we fix $2<p<n$ and $q=p^*$. We write $\ip{\cdot}{\cdot}$ for the
Euclidean inner product and $|\cdot|$ for the Euclidean norm. For $s>2$ and
$\xi,\eta\in\mathbb R^m$, $m\geq1$, we define the convexity remainder by
\begin{align}\label{eq convexity remainder}
\C_s(\xi,\eta)
:=|\xi|^s-|\xi-\eta|^s
-s|\xi-\eta|^{s-2}(\xi-\eta)\cdot\eta.
\end{align}
For $m=1$, the inner product is ordinary multiplication. In terms of $\C_p$,
\eqref{eq convexity intro} reads $\C_p(\xi+\eta,\eta)\geq\cdg|\eta|^p$. For
$\xi\in\Rn\setminus\{0\}$, we define
\begin{align*}
\A(\xi):=
|\xi|^{p-2}\left(I+(p-2)\frac{\xi\otimes\xi}{|\xi|^2}\right),
\end{align*}
and we set $\A(0):=0$. Here, $I$ is the identity matrix and $(\xi\otimes\xi)_{ik}=\xi_i\xi_k$. This is the derivative
of $\xi\mapsto|\xi|^{p-2}\xi$. Its eigenvalues are $(p-1)|\xi|^{p-2}$ in the direction of $\xi$
and $|\xi|^{p-2}$ in the orthogonal directions, and therefore
\begin{align}\label{eq lower matrix bounds}
|\xi|^{p-2}|\eta|^2
\leq\ip{\A(\xi)\eta}{\eta}
\leq(p-1)|\xi|^{p-2}|\eta|^2
\qquad\text{for all }\xi,\eta\in\Rn.
\end{align}

The following two lemmas were proved in \cite{yessirkegenov2026best}. The first one gives the
sharp constant in \eqref{eq convexity intro} together with its cases of equality, and the second
one refines it for small perturbations.

\begin{lem}[{\cite[Lemma~2.1]{yessirkegenov2026best}}]\label{lem sharp convexity}
Let $p>2$ and $m\geq1$. Let $r_0>1$ be the unique root of
$r^{p-1}-(p-1)r-(p-2)=0$ on $(1,\infty)$ and set
$\cdg=(p-1)(1+r_0)^{2-p}$. Then, for every
$\xi,\eta\in\mathbb R^m$,
\begin{align*}
\C_p(\xi,\eta)\geq\cdg|\eta|^p.
\end{align*}
The constant $\cdg$ is sharp, and equality holds if and only if
$\eta=0$ or $\xi=\dfrac{r_0}{1+r_0}\eta$.
\end{lem}

\begin{lem}[{\cite[Lemma~2.2]{yessirkegenov2026best}}]\label{lem remainder estimates}
Let $p>2$. For every $\vartheta\in(0,1)$ there exist
$\tau\in(0,1/2)$ and $c_\vartheta>0$ such that, for
$\xi,\eta\in\Rn$ with $|\eta|\leq\tau|\xi|$,
\begin{align*}
\C_p(\xi+\eta,\eta)-\cdg|\eta|^p
\geq\frac{p(1-\vartheta)}2\ip{\A(\xi)\eta}{\eta}.
\end{align*}
For real scalars $v\geq0$ and $z\in\mathbb R$, we also have
\begin{align*}
\C_p(v+z,z)
\leq\frac{(1+\vartheta)p(p-1)}2v^{p-2}z^2
+c_\vartheta|z|^p.
\end{align*}
\end{lem}

We now turn to the optimizers. Since the infimum in $\D$ runs over all of $\M$, we need to know
how almost optimal elements of $\M$ behave. The following lemma shows that their parameters
converge. It is a consequence of the argument in
\cite[proof of Proposition~4.1(1)]{figalli2019gradient} together with the uniqueness of the
parameters of $U$, and we give a proof in Section~\ref{sec proofs}.

\begin{lem}\label{lem optimizer parameters}
Let $2<p<n$, and let
$V_j=b_jU_{\lambda_j,y_j}\in\M$ satisfy
\begin{align*}
\norm{\nabla(V_j-U)}_{L^{p}(\Rn)}\longrightarrow0.
\end{align*}
Then $b_j\to1$, $\lambda_j\to1$ and $y_j\to0$.
Moreover, for every compact set $K\subset\Rn$,
\begin{align*}
\sup_{x\in K}|\nabla(V_j-U)(x)|\longrightarrow0.
\end{align*}
\end{lem}

For $V\in\M$, let $T_V\M$ denote the tangent space to $\M$ at $V$. Differentiating
$bU_{\lambda,y}$ with respect to $b$, $y$ and $\lambda$ at $(1,0,1)$ gives
\begin{align}\label{eq tangent space}
T_U\M=\operatorname{span}\left\{
U,\partial_1U,\ldots,\partial_nU,
\frac{n-p}{p}U+x\cdot\nabla U\right\},
\end{align}
see \cite[Section~3.1]{figalli2019gradient}. Since $U$ minimizes the Sobolev quotient and
$\norm{U}_{L^{q}(\Rn)}=1$, it satisfies the Euler-Lagrange equation
\cite[(3.1)]{figalli2019gradient}
\begin{align}\label{eq euler lagrange}
-\Delta_pU=S_{n,p}^pU^{q-1}\qquad\text{in }\Rn,
\end{align}
where the $p$-Laplacian is defined by $\Delta_pw:=\operatorname{div}(|\nabla w|^{p-2}\nabla w)$.
Its weak formulation is
\begin{align}\label{eq optimizer weak}
\int_{\Rn}|\nabla U|^{p-2}\nabla U\cdot\nabla\varphi\,dx
=S_{n,p}^p\int_{\Rn}U^{q-1}\varphi\,dx
\end{align}
for every $\varphi\in\Sob$. We write $w\perp T_U\M$ when
\begin{align}\label{eq weighted orthogonality}
\int_{\Rn}U^{q-2}wZ\,dx=0
\qquad\text{for every }Z\in T_U\M.
\end{align}
The next lemma allows us to choose the reference optimizer so that the perturbation satisfies
these orthogonality conditions.

\begin{lem}[{\cite[Lemma~2.2]{zhou2026gradient}}]\label{lem orthogonal optimizer}
Let $2<p<n$. There exist constants $\varepsilon_*(n,p)>0$ and
$C(n,p)>0$ such that the following holds.
If $u\in\Sob$ satisfies
\begin{align*}
\frac{\norm{\nabla(u-U)}_{L^{p}(\Rn)}}{S_{n,p}}
\leq\varepsilon_*(n,p),
\end{align*}
then there exists a positive optimizer $V\in\M$ such that
\begin{align*}
\int_{\Rn}V^{q-2}(u-V)Z\,dx=0
\qquad\text{for every }Z\in T_V\M,
\end{align*}
and
\begin{align*}
\frac{\norm{\nabla(u-V)}_{L^{p}(\Rn)}}
{\norm{\nabla V}_{L^{p}(\Rn)}}
\leq C(n,p)
\frac{\norm{\nabla(u-U)}_{L^{p}(\Rn)}}{S_{n,p}}.
\end{align*}
\end{lem}

The quadratic part of the deficit at $U$ is governed by a weighted eigenvalue problem. Let
$\mathcal H_U$ be the completion of $C_c^\infty(\Rn)$ in the norm
\begin{align*}
\norm{w}_{\mathcal H_U}^2
:=\int_{\Rn}|\nabla U|^{p-2}|\nabla w|^2\,dx
+\int_{\Rn}U^{q-2}w^2\,dx.
\end{align*}
For $w\in\Sob$, H\"older's inequality gives
\begin{align*}
\int_{\Rn}|\nabla U|^{p-2}|\nabla w|^2\,dx
\leq S_{n,p}^{p-2}\norm{\nabla w}_{L^{p}(\Rn)}^2
\end{align*}
and
\begin{align}\label{eq weighted inclusion bounds}
\int_{\Rn}U^{q-2}w^2\,dx
\leq\norm{w}_{L^{q}(\Rn)}^2
\leq S_{n,p}^{-2}\norm{\nabla w}_{L^{p}(\Rn)}^2.
\end{align}
Applying these bounds to smooth approximations shows that
$\Sob$ is continuously included in $\mathcal H_U$. Although $\Rn$ is unbounded, the following
weighted embedding is compact.

\begin{lem}[{\cite[(6.5) and Corollary~6.2]{figalli2019gradient}}]\label{lem weighted compactness}
Let $2<p<n$. The embedding
\begin{align}\label{eq lower compact embedding}
\mathcal H_U\hookrightarrow L^{2}(\Rn,U^{q-2}\,dx)
\end{align}
is compact. In particular, every bounded sequence in $\mathcal H_U$
has a subsequence that converges strongly in
$L^{2}(\Rn,U^{q-2}\,dx)$.
\end{lem}

\begin{lem}[{\cite[Proposition~3.1 and (3.6)-(3.8)]{figalli2019gradient}}]\label{lem spectral gap}
Let $2<p<n$. The weighted eigenvalue problem
\begin{align*}
-\operatorname{div}\left(\A(\nabla U)\nabla w\right)
=\lambda U^{q-2}w
\end{align*}
on $\mathcal H_U$ has discrete spectrum. Its first two distinct
eigenvalues are $(p-1)S_{n,p}^p$ and $(q-1)S_{n,p}^p$, with eigenspaces
\begin{align*}
\operatorname{span}\{U\}
\quad\text{and}\quad
\operatorname{span}\left\{\partial_1U,\ldots,\partial_nU,
\frac{n-p}{p}U+x\cdot\nabla U\right\},
\end{align*}
respectively. Its third distinct eigenvalue $\Lambda$ satisfies
$\Lambda>(q-1)S_{n,p}^p$, and
\begin{align}\label{eq lower spectral gap}
\int_{\Rn}\ip{\A(\nabla U)\nabla w}{\nabla w}\,dx
\geq\Lambda\int_{\Rn}U^{q-2}w^2\,dx
\end{align}
for every $w\in\mathcal H_U$ satisfying $w\perp T_U\M$.
\end{lem}

The two eigenspaces in Lemma~\ref{lem spectral gap} together span $T_U\M$ in
\eqref{eq tangent space}. For $w\in\mathcal H_U$, the weighted gradient is understood by
continuous extension from $C_c^\infty(\Rn)$. Indeed, \eqref{eq lower matrix bounds} makes
$w\mapsto\A(\nabla U)^{1/2}\nabla w$ a bounded linear map into
$L^{2}(\Rn;\Rn)$, where the square root is the nonnegative symmetric
matrix square root. The integral in \eqref{eq lower spectral gap}
is the squared norm of this field.

Finally, direct differentiation of the radial profile gives
\begin{align}\label{eq radial derivative}
U'(r)=-a_{n,p}\frac{n-p}{p-1}
r^{1/(p-1)}
\left(1+r^{p/(p-1)}\right)^{-n/p},
\qquad r>0.
\end{align}
Thus, $\nabla U$ is continuous on $\Rn$, vanishes at the origin and is nonzero away from it.

We are now ready to state the main result. Recall that $\cloc$ is defined in
\eqref{eq local constant}.

\begin{thm}\label{thm main}
Let $2<p<n$. Then
\begin{align*}
\cloc=\cdg=(p-1)(1+r_0)^{2-p},
\end{align*}
where $r_0>1$ is the unique root of
$r^{p-1}-(p-1)r-(p-2)=0$ on $(1,\infty)$.
\end{thm}

The right-hand side in Theorem~\ref{thm main} depends only on $p$. Let us fix $n\geq3$ and let
$p\downarrow2$. By \cite[Corollary~2.4]{yessirkegenov2026best}, we have $\cdg\to1$. On the other
hand, the same definition \eqref{eq local constant} at $p=2$ gives \eqref{eq be local constant}.
This leads to the following corollary.

\begin{cor}\label{cor dimension}
Let $2<p<n$. Then $\cloc$ does not depend on $n$. Moreover, for every $n\geq3$,
\begin{align*}
\lim_{p\downarrow2}\cloc=1>\frac{4}{n+4}=c_{\mathrm{loc}}^{\mathrm{BE}}(n).
\end{align*}
In particular, the best local constant is discontinuous at $p=2$.
\end{cor}

Let us now compare the local and global constants. By homogeneity, the constant
$c_{\mathrm{glob}}$ in \eqref{eq global constant} coincides with the constant
$c(n,p)$ in \eqref{eq zhou zou}. For $p>2$, \cite[Theorem~1.1]{zhou2026gradient}
gives
\begin{align*}
c_{\mathrm{glob}}\leq2\left(1-2^{-p/n}\right)\leq\frac{2p\log2}{n}.
\end{align*}
The right-hand side is smaller than $\cdg$ whenever $n>2p\log2/\cdg$. Together with
Theorem~\ref{thm main}, this gives the following corollary.

\begin{cor}\label{cor global}
Let $2<p<n$ and suppose that
\begin{align*}
n>\frac{2p\log2}{\cdg}.
\end{align*}
Then
\begin{align*}
c_{\mathrm{glob}}<\cloc.
\end{align*}
\end{cor}

\section{Proofs}\label{sec proofs}
\begin{proof}[\textbf{Proof of Lemma \ref{lem optimizer parameters}}]
The Sobolev inequality gives $V_j\to U$ in $L^q(\Rn)$. Since
$\norm{U_{\lambda_j,y_j}}_{L^{q}(\Rn)}=1$, it follows that
$|b_j|\to1$. Moreover, $b_j<0$ would imply $|V_j-U|\geq U$
and hence $\norm{V_j-U}_{L^{q}(\Rn)}\geq1$. Thus $b_j>0$
for all sufficiently large $j$, so $b_j\to1$.

The sequences $\{\lambda_j\}$, $\{1/\lambda_j\}$ and $\{y_j\}$
are bounded. Indeed, if $\lambda_j\to\infty$ along a subsequence,
then
\begin{align*}
\int_{B(y_j,1/\lambda_j)}|V_j|^q\,dx
=|b_j|^q\int_{B(0,1)}U^q\,dx
\longrightarrow\int_{B(0,1)}U^q\,dx>0.
\end{align*}
On the other hand, strong $L^q$ convergence implies
$|V_j|^q\to U^q$ in $L^1(\Rn)$, so absolute continuity of the
integral makes the left-hand side tend to zero, since
$|B(y_j,1/\lambda_j)|\to0$. This is a contradiction.
If $\lambda_j\to0$ along a subsequence, then
$\norm{V_j}_{L^{\infty}(\Rn)}
=|b_j|\lambda_j^{(n-p)/p}U(0)\to0$, contradicting
$V_j\to U$ in $L^q(B(0,1))$. Hence the scales are bounded above
and bounded away from zero. With these bounds, $|y_j|\to\infty$
would imply $V_j\to0$ uniformly on $B(0,1)$, by the decay of
$U$, which gives the same contradiction. Thus the centers are
bounded as well.

Consequently, from any subsequence we may extract a further
subsequence such that
\begin{align*}
(b_j,\lambda_j,y_j)\longrightarrow(1,\lambda,y)
\in\mathbb R\times(0,\infty)\times\Rn.
\end{align*}
The explicit profile gives $V_j\to U_{\lambda,y}$ locally
uniformly. Since $V_j\to U$ in $L^q(\Rn)$, we obtain
$U_{\lambda,y}=U$. The unique maximum of $U_{\lambda,y}$ occurs
at $y$, so $y=0$. Comparing the values at zero then gives
$\lambda^{(n-p)/p}U(0)=U(0)$, and hence $\lambda=1$.
Every convergent subsequence of the parameters has this same
limit, so $b_j\to1$, $\lambda_j\to1$ and $y_j\to0$ for the
full sequence.

Finally, for every nonempty compact set $K\subset\Rn$,
\begin{align*}
\nabla V_j(x)
&=b_j\lambda_j^{n/p}\nabla U\bigl(\lambda_j(x-y_j)\bigr),\\
\sup_{x\in K}|\lambda_j(x-y_j)-x|&\longrightarrow0.
\end{align*}
For sufficiently large $j$, the sets $K$ and $\lambda_j(K-y_j)$
lie in a fixed compact set. Uniform continuity of $\nabla U$
on that set, together with $b_j\lambda_j^{n/p}\to1$, yields
\begin{align*}
\sup_{x\in K}|\nabla(V_j-U)(x)|\longrightarrow0.
\end{align*}
\end{proof}

\begin{proof}[\textbf{Proof of Theorem \ref{thm main}}]
Throughout the proof, we write $S:=S_{n,p}$.
\noindent\textbf{(i) Upper bound.}
Recall the Euler-Lagrange equation \eqref{eq euler lagrange} and its weak formulation
\eqref{eq optimizer weak}. Let $\varphi\in\Sob$. By \eqref{eq convexity remainder},
\begin{align*}
|\nabla U+\nabla\varphi|^p
&=|\nabla U|^p
+p|\nabla U|^{p-2}\nabla U\cdot\nabla\varphi+\C_p(\nabla U+\nabla\varphi,\nabla\varphi).
\end{align*}
Integrating and using $\norm{\nabla U}_{L^{p}(\Rn)}^p=S^p$, we obtain
\begin{align*}
\norm{\nabla(U+\varphi)}_{L^{p}(\Rn)}^p
&=S^p
+p\int_{\Rn}|\nabla U|^{p-2}\nabla U\cdot\nabla\varphi\,dx\\
&\quad+\int_{\Rn}
\C_p(\nabla U+\nabla\varphi,\nabla\varphi)\,dx\\
&=S^p+pS^p\int_{\Rn}U^{q-1}\varphi\,dx\\
&\quad+\int_{\Rn}
\C_p(\nabla U+\nabla\varphi,\nabla\varphi)\,dx,
\end{align*}
where the last equality follows from \eqref{eq optimizer weak}.
Subtracting $S^p\norm{U+\varphi}_{L^{q}(\Rn)}^p$ gives the exact identity
\begin{align}\label{eq deficit expansion}
\E(U+\varphi)
&=\int_{\Rn}
\C_p(\nabla U+\nabla\varphi,\nabla\varphi)\,dx\notag\\
&\quad-S^p\left(
\norm{U+\varphi}_{L^{q}(\Rn)}^p-1
-p\int_{\Rn}U^{q-1}\varphi\,dx\right).
\end{align}
Next, we show that the expression in parentheses in
\eqref{eq deficit expansion} is nonnegative. Since
$\norm{U}_{L^{q}(\Rn)}=1$, H\"older's inequality yields
\begin{align*}
1+\int_{\Rn}U^{q-1}\varphi\,dx
&=\int_{\Rn}U^{q-1}(U+\varphi)\,dx\\
&\leq\int_{\Rn}U^{q-1}|U+\varphi|\,dx\\
&\leq\norm{U}_{L^{q}(\Rn)}^{q-1}
\norm{U+\varphi}_{L^{q}(\Rn)}
=\norm{U+\varphi}_{L^{q}(\Rn)}.
\end{align*}
Moreover, convexity of $t\mapsto t^p$ on $[0,\infty)$ gives
$t^p\geq1+p(t-1)$ for every $t\geq0$. Applying this with
$t=\norm{U+\varphi}_{L^{q}(\Rn)}$, we find
\begin{align*}
\norm{U+\varphi}_{L^{q}(\Rn)}^p
&\geq1+p\left(\norm{U+\varphi}_{L^{q}(\Rn)}-1\right)\\
&\geq1+p\int_{\Rn}U^{q-1}\varphi\,dx.
\end{align*}
Consequently, \eqref{eq deficit expansion} implies
\begin{align}\label{eq deficit upper}
\E(U+\varphi)
\leq\int_{\Rn}
\C_p(\nabla U+\nabla\varphi,\nabla\varphi)\,dx.
\end{align}
We now construct a perturbation for which the integral in
\eqref{eq deficit upper} equals $\cdg$ times the $p$th power of
its gradient norm. The equation defining $r_0$ gives
\begin{align*}
r_0^p=(p-1)r_0^2+(p-2)r_0.
\end{align*}
Thus, for every $\xi\in\Rn$, \eqref{eq convexity remainder} yields
\begin{align}\label{eq convexity equality configuration}
\C_p(-r_0\xi,-(1+r_0)\xi)
&=\left(r_0^p-1+p(1+r_0)\right)|\xi|^p\notag\\
&=\left((p-1)r_0^2+2(p-1)r_0+p-1\right)|\xi|^p\notag\\
&=(p-1)(1+r_0)^2|\xi|^p\notag\\
&=\cdg|(1+r_0)\xi|^p.
\end{align}
We also have $\C_p(\xi,0)=0$. We therefore seek a perturbation
$\varphi_\varepsilon$ whose gradient equals
$-(1+r_0)\nabla U$ on a shrinking region and vanishes elsewhere. Let us fix $a\in(0,U(0))$. For $0<\varepsilon<U(0)-a$, we define
\begin{align*}
S_\varepsilon&:=\{x\in\Rn:a<U(x)<a+\varepsilon\},\\
T_\varepsilon(s)&:=
\begin{cases}
0,&s\leq a,\\
s-a,&a<s<a+\varepsilon,\\
\varepsilon,&s\geq a+\varepsilon,
\end{cases}\\
\varphi_\varepsilon&:=-(1+r_0)T_\varepsilon(U),
\qquad
u_\varepsilon:=U+\varphi_\varepsilon.
\end{align*}
The function $T_\varepsilon$ is Lipschitz and vanishes at zero.
Moreover, $T_\varepsilon(U)$ vanishes outside the bounded ball
$\{U>a\}$. The Sobolev chain rule gives
$T_\varepsilon(U)\in W^{1,p}(\Rn)$ with compact support and hence
$T_\varepsilon(U)\in\Sob$ by smooth approximation. Since $U$ is
strictly decreasing in the radial variable away from the origin,
the level sets $\{U=a\}$ and $\{U=a+\varepsilon\}$ are spheres and
have Lebesgue measure zero. Consequently,
\begin{align}\label{eq strip gradients}
\nabla\varphi_\varepsilon
&=-(1+r_0)\mathbf{1}_{S_\varepsilon}\nabla U
\qquad\text{almost everywhere},\notag\\
\nabla u_\varepsilon
&=
\begin{cases}
-r_0\nabla U,&\text{on }S_\varepsilon,\\
\nabla U,&\text{on }\Rn\setminus S_\varepsilon.
\end{cases}
\end{align}
Let us set
\begin{align*}
t_\varepsilon:=\norm{\nabla\varphi_\varepsilon}_{L^{p}(\Rn)}.
\end{align*}
By \eqref{eq strip gradients},
\begin{align*}
t_\varepsilon^p
=(1+r_0)^p\int_{S_\varepsilon}|\nabla U|^p\,dx.
\end{align*}
Testing \eqref{eq optimizer weak} with $T_\varepsilon(U)$, we obtain
\begin{align}\label{eq strip energy}
\frac{t_\varepsilon^p}{(1+r_0)^p}
&=\int_{S_\varepsilon}|\nabla U|^p\,dx\notag\\
&=\int_{\Rn}|\nabla U|^{p-2}\nabla U
\cdot\nabla T_\varepsilon(U)\,dx\notag\\
&=S^p\int_{\Rn}U^{q-1}T_\varepsilon(U)\,dx.
\end{align}
Choosing a fixed $a'$ with $a<a'<U(0)$ and restricting to
$0<\varepsilon<a'-a$, on $\{U>a'\}$, we get
$T_\varepsilon(U)=\varepsilon$. On the other hand, everywhere
\begin{align*}
0\leq T_\varepsilon(U)\leq
\varepsilon\mathbf{1}_{\{U>a\}}.
\end{align*}
It follows from \eqref{eq strip energy} that
\begin{align*}
\varepsilon S^p\int_{\{U>a'\}}U^{q-1}\,dx
\leq\frac{t_\varepsilon^p}{(1+r_0)^p}
\leq\varepsilon S^p\int_{\{U>a\}}U^{q-1}\,dx.
\end{align*}
Both integrals are finite and strictly positive since the sets
are bounded balls of positive measure and $U$ is bounded and
positive. Therefore, there exist constants $c,C>0$, depending on
$n,p,a,a'$ and independent of $\varepsilon$ such that
\begin{align}\label{eq strip perturbation size}
c\varepsilon\leq t_\varepsilon^p\leq C\varepsilon.
\end{align}
In particular, $t_\varepsilon>0$ and $t_\varepsilon\to0$, so
$u_\varepsilon\to U$ in $\Sob$. On $S_\varepsilon$, we apply
\eqref{eq convexity equality configuration} with $\xi=\nabla U$.
On the complement, $\nabla\varphi_\varepsilon=0$ and the remainder
vanishes. Applying \eqref{eq strip gradients}, we conclude that
\begin{align}\label{eq strip gradient remainder}
\int_{\Rn}\C_p(\nabla U+\nabla\varphi_\varepsilon,
\nabla\varphi_\varepsilon)\,dx
&=\cdg\int_{\Rn}|\nabla\varphi_\varepsilon|^p\,dx\notag\\
&=\cdg t_\varepsilon^p.
\end{align}
Substituting \eqref{eq strip gradient remainder} into
\eqref{eq deficit upper} gives
\begin{align}\label{eq strip deficit upper}
0\leq\E(u_\varepsilon)\leq\cdg t_\varepsilon^p.
\end{align}

It remains to compare $t_\varepsilon$ with the distance to the full
optimizer family. Taking $U$ in the definition of $\D$, we have
\begin{align*}
\D(u_\varepsilon)
\leq\norm{\nabla(u_\varepsilon-U)}_{L^{p}(\Rn)}
=t_\varepsilon.
\end{align*}
For each $\varepsilon$, we choose
$V_\varepsilon=b_\varepsilon U_{\lambda_\varepsilon,y_\varepsilon}
\in\M$ such that
\begin{align}\label{eq approximate optimizer}
\norm{\nabla(u_\varepsilon-V_\varepsilon)}_{L^{p}(\Rn)}
\leq\D(u_\varepsilon)+t_\varepsilon^2.
\end{align}
Such a choice is possible by the definition of the infimum and
$t_\varepsilon>0$. The triangle inequality gives
\begin{align*}
\norm{\nabla(V_\varepsilon-U)}_{L^{p}(\Rn)}
&\leq\norm{\nabla(V_\varepsilon-u_\varepsilon)}_{L^{p}(\Rn)}
+\norm{\nabla(u_\varepsilon-U)}_{L^{p}(\Rn)}\\
&\leq\D(u_\varepsilon)+t_\varepsilon^2+t_\varepsilon\\
&\leq2t_\varepsilon+t_\varepsilon^2\longrightarrow0.
\end{align*}
By the Sobolev inequality, it follows that
\begin{align}\label{eq optimizer convergence}
\norm{V_\varepsilon-U}_{L^{q}(\Rn)}
\leq S^{-1}\norm{\nabla(V_\varepsilon-U)}_{L^{p}(\Rn)}
\longrightarrow0.
\end{align}
By Lemma \ref{lem optimizer parameters},
\begin{align}\label{eq optimizer parameters}
b_\varepsilon\longrightarrow1,\qquad
\lambda_\varepsilon\longrightarrow1,\qquad
y_\varepsilon\longrightarrow0.
\end{align}
Moreover,
\begin{align*}
\sup_{x\in K}|\nabla(V_\varepsilon-U)(x)|\longrightarrow0
\end{align*}
for every fixed compact set $K\subset\Rn$.
We apply this to the compact annulus
\begin{align*}
K:=\{x\in\Rn:a\leq U(x)\leq a'\}.
\end{align*}
Since $0<a<a'<U(0)$, the annulus is disjoint from the origin, and
$\min_K|\nabla U|>0$. For $0<\varepsilon<a'-a$ we have
$S_\varepsilon\subset K$. By \eqref{eq strip gradients},
\begin{align*}
t_\varepsilon^p
&=(1+r_0)^p\int_{S_\varepsilon}|\nabla U|^p\,dx\\
&\geq(1+r_0)^p
\left(\min_K|\nabla U|\right)^p|S_\varepsilon|.
\end{align*}
It follows that
\begin{align*}
\norm{\nabla(V_\varepsilon-U)}_{L^{p}(S_\varepsilon)}
&\leq |S_\varepsilon|^{1/p}
\sup_K|\nabla(V_\varepsilon-U)|\\
&\leq
\frac{t_\varepsilon}
{(1+r_0)\min_K|\nabla U|}
\sup_K|\nabla(V_\varepsilon-U)|\\
&=o(t_\varepsilon).
\end{align*}
Restricting \eqref{eq approximate optimizer} to $S_\varepsilon$
and using the reverse triangle inequality, we obtain
\begin{align*}
\D(u_\varepsilon)+t_\varepsilon^2
&\geq\norm{\nabla(u_\varepsilon-V_\varepsilon)}_{L^{p}(S_\varepsilon)}\\
&\geq\norm{\nabla\varphi_\varepsilon}_{L^{p}(S_\varepsilon)}
-\norm{\nabla(V_\varepsilon-U)}_{L^{p}(S_\varepsilon)}\\
&=t_\varepsilon-o(t_\varepsilon).
\end{align*}
Here, the last equality uses the fact that
$\nabla\varphi_\varepsilon$ vanishes outside $S_\varepsilon$.
Combining this with $\D(u_\varepsilon)\leq t_\varepsilon$ and
dividing by $t_\varepsilon>0$, we conclude that
\begin{align}\label{eq distance comparison}
\frac{\D(u_\varepsilon)}{t_\varepsilon}\longrightarrow1.
\end{align}
In particular, $\D(u_\varepsilon)>0$ for all sufficiently small
$\varepsilon$. Dividing \eqref{eq strip deficit upper} by
$\D(u_\varepsilon)^p$, we obtain
\begin{align*}
\frac{\E(u_\varepsilon)}{\D(u_\varepsilon)^p}
\leq\cdg\left(\frac{t_\varepsilon}{\D(u_\varepsilon)}\right)^p.
\end{align*}
By \eqref{eq distance comparison}, the right-hand side converges
to $\cdg$. Taking the limit superior in this upper estimate gives
\begin{align}\label{eq local upper quotient}
\limsup_{\varepsilon\downarrow0}
\frac{\E(u_\varepsilon)}{\D(u_\varepsilon)^p}
\leq\cdg.
\end{align}
Finally, we normalize the gradient norm. The reverse triangle
inequality gives
\begin{align*}
\left|\norm{\nabla u_\varepsilon}_{L^{p}(\Rn)}-S\right|
\leq\norm{\nabla(u_\varepsilon-U)}_{L^{p}(\Rn)}
=t_\varepsilon\longrightarrow0.
\end{align*}
Thus, for small $\varepsilon$, the functions
\begin{align*}
v_\varepsilon:=
\frac{u_\varepsilon}
{\norm{\nabla u_\varepsilon}_{L^{p}(\Rn)}}
\end{align*}
are well defined and have unit gradient norm. By homogeneity,
\begin{align*}
0<\D(v_\varepsilon)
&=\frac{\D(u_\varepsilon)}
{\norm{\nabla u_\varepsilon}_{L^{p}(\Rn)}}
\leq\frac{t_\varepsilon}{S-t_\varepsilon}\longrightarrow0,\\
\frac{\E(v_\varepsilon)}{\D(v_\varepsilon)^p}
&=\frac{\E(u_\varepsilon)}{\D(u_\varepsilon)^p}.
\end{align*}
For every fixed $\delta>0$, the functions $v_\varepsilon$ are
therefore admissible in the local infimum of radius $\delta$
for all sufficiently small $\varepsilon$. Thus,
\begin{align*}
\inf_{\substack{u\in\Sob,\ \norm{\nabla u}_{L^{p}(\Rn)}=1\\
0<\D(u)<\delta}}
\frac{\E(u)}{\D(u)^p}
\leq\frac{\E(v_\varepsilon)}{\D(v_\varepsilon)^p}
\end{align*}
for all such $\varepsilon$. Taking the limit inferior as
$\varepsilon\downarrow0$ and then using the upper estimate
\eqref{eq local upper quotient}, which is unchanged by normalization,
we obtain
\begin{align*}
\inf_{\substack{u\in\Sob,\ \norm{\nabla u}_{L^{p}(\Rn)}=1\\
0<\D(u)<\delta}}
\frac{\E(u)}{\D(u)^p}
&\leq\liminf_{\varepsilon\downarrow0}
\frac{\E(v_\varepsilon)}{\D(v_\varepsilon)^p}\\
&\leq\limsup_{\varepsilon\downarrow0}
\frac{\E(v_\varepsilon)}{\D(v_\varepsilon)^p}
\leq\cdg.
\end{align*}
Hence, the limit inferior would already suffice to bound the local
infimum, while \eqref{eq local upper quotient} provides the stronger
bound on the limit superior.
Letting $\delta\downarrow0$ in \eqref{eq local constant} proves
\begin{align}\label{eq local upper bound}
\cloc\leq\cdg.
\end{align}

\smallskip
\noindent\textbf{(ii) Lower bound.}
Suppose, by contradiction, that $\cloc<\cdg$.
By \eqref{eq local constant}, there exist $\delta\in(0,\cdg)$
and a sequence $u_j\in\Sob$ such that
\begin{align}\label{eq lower counterexample}
\norm{\nabla u_j}_{L^{p}(\Rn)}=1,\qquad
0<\D(u_j)\longrightarrow0,\qquad
\E(u_j)<(\cdg-\delta)\D(u_j)^p.
\end{align}
We first choose the amplitude, scale and center of the reference
optimizer so that the remaining perturbation satisfies weighted
orthogonality conditions. Let us choose $b_jU_{\lambda_j,y_j}\in\M$ with
\begin{align*}
\norm{\nabla(u_j-b_jU_{\lambda_j,y_j})}_{L^{p}(\Rn)}
\leq2\D(u_j).
\end{align*}
The reverse triangle inequality gives
\begin{align*}
\left|1-|b_j|S\right|
&=\left|\norm{\nabla u_j}_{L^{p}(\Rn)}
-\norm{\nabla(b_jU_{\lambda_j,y_j})}_{L^{p}(\Rn)}\right|\\
&\leq2\D(u_j)\longrightarrow0.
\end{align*}
In particular, $|b_j|\to S^{-1}$. Define
\begin{align*}
\widetilde u_j(x)
:=b_j^{-1}\lambda_j^{-(n-p)/p}
u_j\left(y_j+\frac{x}{\lambda_j}\right).
\end{align*}
A change of variables yields
\begin{align*}
\norm{\nabla(\widetilde u_j-U)}_{L^{p}(\Rn)}
&=|b_j|^{-1}
\norm{\nabla(u_j-b_jU_{\lambda_j,y_j})}_{L^{p}(\Rn)}\\
&\leq2|b_j|^{-1}\D(u_j)\longrightarrow0.
\end{align*}
Moreover, the same change of variables gives
\begin{align*}
\norm{\widetilde u_j}_{L^{q}(\Rn)}
&=|b_j|^{-1}\norm{u_j}_{L^{q}(\Rn)},\\
\norm{\nabla\widetilde u_j}_{L^{p}(\Rn)}
&=|b_j|^{-1}\norm{\nabla u_j}_{L^{p}(\Rn)}.
\end{align*}
The transformation maps $\M$ onto itself, so
\begin{align*}
\E(\widetilde u_j)=|b_j|^{-p}\E(u_j),
\qquad
\D(\widetilde u_j)=|b_j|^{-1}\D(u_j).
\end{align*}
Consequently, it preserves both ratios
\begin{align*}
\frac{\E(u_j)}{\D(u_j)^p}
\qquad\text{and}\qquad
\frac{\D(u_j)}{\norm{\nabla u_j}_{L^{p}(\Rn)}}.
\end{align*}
We keep the notation $u_j$ for the transformed sequence.
We now have $u_j\to U$ in $\Sob$ and, by the Sobolev inequality,
in $L^{q}(\Rn)$. By Lemma \ref{lem orthogonal optimizer}, after adjusting the reference
optimizer and applying the amplitude, translation and dilation
symmetries, we may assume that
\begin{align}\label{eq lower orthogonal sequence}
u_j=U+\varphi_j,\qquad
\varphi_j\perp T_U\M,\qquad
0<\D(u_j)\leq t_j:=
\norm{\nabla\varphi_j}_{L^{p}(\Rn)}\longrightarrow0.
\end{align}
Here $U$ is an admissible competitor for $\D(u_j)$, and positivity
of the distance is preserved by the transformations.
The quotient inequality in \eqref{eq lower counterexample} now implies
\begin{align}\label{eq lower transverse counterexample}
\E(U+\varphi_j)
<(\cdg-\delta)\D(u_j)^p
\leq(\cdg-\delta)t_j^p.
\end{align}

We use the compactness of Lemma \ref{lem weighted compactness}
and the spectral gap of Lemma \ref{lem spectral gap}.
We choose $\vartheta\in(0,1)$ so small that
\begin{align}\label{eq lower theta}
(1-\vartheta)\Lambda>(1+\vartheta)(q-1)S^p.
\end{align}
Such a choice is possible because $\Lambda>(q-1)S^p$.
For the sequence in \eqref{eq lower orthogonal sequence}, let
\begin{align*}
m_j^2:=\int_{\Rn}U^{q-2}\varphi_j^2\,dx.
\end{align*}
Since $U>0$ and $t_j>0$, we have $m_j>0$. By \eqref{eq weighted inclusion bounds}, we also have
\begin{align*}
m_j^2\leq\norm{\varphi_j}_{L^{q}(\Rn)}^2\leq S^{-2}t_j^2.
\end{align*} 
Applying Lemma \ref{lem sharp convexity} with the first argument
$\xi+\eta$, we obtain
\begin{align}\label{eq lower sharp convexity}
\C_p(\xi+\eta,\eta)\geq\cdg|\eta|^p
\qquad\text{for all }\xi,\eta\in\Rn,
\end{align}
where $\cdg=(p-1)(1+r_0)^{2-p}$.
By Lemma \ref{lem remainder estimates}, for the fixed
$\vartheta\in(0,1)$ there exists $\tau\in(0,1/2)$ such that
\begin{align}\label{eq lower refined convexity}
\C_p(\xi+\eta,\eta)-\cdg|\eta|^p
\geq\frac{p(1-\vartheta)}2\ip{\A(\xi)\eta}{\eta}
\qquad\text{if }|\eta|\leq\tau|\xi|,
\end{align}
for all $\xi,\eta\in\Rn$.
Applying the scalar estimate in the same lemma with $p$ replaced
by $q>2$ also gives
\begin{align}\label{eq lower scalar remainder}
\C_q(v+z,z)
\leq(1+\vartheta)\frac{q(q-1)}2v^{q-2}z^2+C|z|^q
\qquad(v\geq0,\ z\in\mathbb R).
\end{align}
Here and below, constants may depend on $n,p,\vartheta$ but are
independent of $j$.

We now estimate the scalar contribution to the deficit.
Since $p/q<1$ and $\int_{\Rn}U^q\,dx=1$, concavity of
$t\mapsto t^{p/q}$ on $[0,\infty)$ gives
\begin{align*}
\norm{U+\varphi_j}_{L^{q}(\Rn)}^p-1
&\leq\frac pq\left(
\norm{U+\varphi_j}_{L^{q}(\Rn)}^q-1\right)\\
&=p\int_{\Rn}U^{q-1}\varphi_j\,dx
+\frac pq\int_{\Rn}\C_q(U+\varphi_j,\varphi_j)\,dx.
\end{align*}
Substitution into \eqref{eq deficit expansion} yields
\begin{align}\label{eq lower deficit estimate}
\E(U+\varphi_j)
&\geq\int_{\Rn}
\C_p(\nabla U+\nabla\varphi_j,\nabla\varphi_j)\,dx\notag\\
&\quad-\frac pqS^p\int_{\Rn}
\C_q(U+\varphi_j,\varphi_j)\,dx.
\end{align}
Applying \eqref{eq lower scalar remainder} with $v=U$ and
$z=\varphi_j$, and recalling the definition of $m_j$, we obtain
\begin{align}\label{eq lower potential estimate}
\frac pqS^p\int_{\Rn}\C_q(U+\varphi_j,\varphi_j)\,dx
\leq\frac{p(q-1)}2(1+\vartheta)S^pm_j^2
+C\norm{\varphi_j}_{L^{q}(\Rn)}^q.
\end{align}
The last term is negligible compared with $t_j^p$. Indeed, the
Sobolev inequality gives
\begin{align}\label{eq lower higher remainder}
0\leq
\frac{\norm{\varphi_j}_{L^{q}(\Rn)}^q}{t_j^p}
\leq S^{-q}t_j^{q-p}\longrightarrow0,
\qquad q-p=\frac{p^2}{n-p}>0.
\end{align}
Let us define
\begin{align*}
G_j:=\{x\in\Rn:|\nabla\varphi_j(x)|
\leq\tau|\nabla U(x)|\}.
\end{align*}
On $G_j$, \eqref{eq lower refined convexity} gives
\begin{align*}
\C_p(\nabla U+\nabla\varphi_j,\nabla\varphi_j)
&\geq\cdg|\nabla\varphi_j|^p\\
&\quad+\frac{p(1-\vartheta)}2
\ip{\A(\nabla U)\nabla\varphi_j}{\nabla\varphi_j}.
\end{align*}
On $\Rn\setminus G_j$, we apply \eqref{eq lower sharp convexity}.
Integrating over the two sets therefore gives
\begin{align}\label{eq lower gradient estimate}
\int_{\Rn}\C_p(\nabla U+\nabla\varphi_j,\nabla\varphi_j)\,dx
&\geq\cdg t_j^p\notag\\
&\quad+\frac{p(1-\vartheta)}2
\int_{G_j}\ip{\A(\nabla U)\nabla\varphi_j}{\nabla\varphi_j}\,dx.
\end{align}
Combining \eqref{eq lower deficit estimate},
\eqref{eq lower potential estimate}, and
\eqref{eq lower gradient estimate} with
\eqref{eq lower transverse counterexample}, we obtain
\begin{align*}
&\delta t_j^p+\frac{p(1-\vartheta)}2
\int_{G_j}\ip{\A(\nabla U)\nabla\varphi_j}{\nabla\varphi_j}\,dx\\
&\qquad\leq\frac{p(q-1)}2(1+\vartheta)S^pm_j^2
+C\norm{\varphi_j}_{L^{q}(\Rn)}^q.
\end{align*}
By \eqref{eq lower higher remainder}, for all sufficiently large $j$,
\begin{align*}
C\norm{\varphi_j}_{L^{q}(\Rn)}^q\leq\frac{\delta}{2}t_j^p.
\end{align*}
Subtracting this bound and multiplying by $2/p$ yields
\begin{align}\label{eq lower key estimate}
\frac{\delta}{p}t_j^p
&+(1-\vartheta)
\int_{G_j}\ip{\A(\nabla U)\nabla\varphi_j}{\nabla\varphi_j}\,dx\notag\\
&\leq(1+\vartheta)(q-1)S^pm_j^2.
\end{align}
Both terms on the left are nonnegative. Dropping the integral term
and using $m_j>0$, we find
\begin{align}\label{eq lower scale comparison}
\frac{t_j^p}{m_j^2}
\leq\frac{p(1+\vartheta)(q-1)S^p}{\delta}.
\end{align}
On $\Rn\setminus G_j$, we have
$|\nabla U|<\tau^{-1}|\nabla\varphi_j|$.
The upper bound in \eqref{eq lower matrix bounds} consequently gives
\begin{align}\label{eq lower complementary estimate}
\int_{\Rn\setminus G_j}
\ip{\A(\nabla U)\nabla\varphi_j}{\nabla\varphi_j}\,dx
&\leq(p-1)\int_{\Rn\setminus G_j}
|\nabla U|^{p-2}|\nabla\varphi_j|^2\,dx\notag\\
&\leq(p-1)\tau^{2-p}t_j^p.
\end{align}
Set $w_j:=\varphi_j/m_j$. Then
\begin{align*}
\int_{\Rn}U^{q-2}w_j^2\,dx=1,
\qquad w_j\perp T_U\M.
\end{align*}
Dividing \eqref{eq lower key estimate} by $m_j^2$ and discarding
its first term gives
\begin{align}\label{eq lower normalized estimate}
(1-\vartheta)
\int_{G_j}\ip{\A(\nabla U)\nabla w_j}{\nabla w_j}\,dx
\leq(1+\vartheta)(q-1)S^p.
\end{align}
On the complement, \eqref{eq lower complementary estimate} and
\eqref{eq lower scale comparison} give
\begin{align*}
\int_{\Rn\setminus G_j}
\ip{\A(\nabla U)\nabla w_j}{\nabla w_j}\,dx
&\leq(p-1)\tau^{2-p}\frac{t_j^p}{m_j^2}\\
&\leq(p-1)\tau^{2-p}
\frac{p(1+\vartheta)(q-1)S^p}{\delta}.
\end{align*}
By the lower bound in \eqref{eq lower matrix bounds}, these estimates
control the weighted gradient norm over $\Rn$. Together with the
weighted $L^2$ normalization, they show that $(w_j)$ is bounded
in $\mathcal H_U$. Passing to a subsequence and using
\eqref{eq lower compact embedding}, we obtain
\begin{align}\label{eq lower compact limit}
w_j&\rightharpoonup w\quad\text{in }\mathcal H_U,\notag\\
w_j&\longrightarrow w\quad\text{in }L^{2}(\Rn,U^{q-2}\,dx).
\end{align}
Strong convergence gives
\begin{align}\label{eq lower limit normalization}
\int_{\Rn}U^{q-2}w^2\,dx=1.
\end{align}
Every $Z\in T_U\M$ belongs to $L^{q}(\Rn)$ by the explicit profile,
so $\int_{\Rn}U^{q-2}Z^2\,dx\leq\norm{Z}_{L^{q}(\Rn)}^2<\infty$.
Hence, by Cauchy-Schwarz,
\begin{align*}
\left|\int_{\Rn}U^{q-2}(w_j-w)Z\,dx\right|
&\leq\norm{w_j-w}_{L^{2}(\Rn,U^{q-2}\,dx)}
\left(\int_{\Rn}U^{q-2}Z^2\,dx\right)^{1/2}\\
&\longrightarrow0.
\end{align*}
Since $w_j\perp T_U\M$, it follows that $w\perp T_U\M$.

It remains to pass to the limit in the integrals over $G_j$.
After taking a further subsequence, we may arrange
$\sum_jt_j^p<\infty$. Then
\begin{align*}
\int_{\Rn}\sum_j|\nabla\varphi_j|^p\,dx
=\sum_jt_j^p<\infty,
\end{align*}
so $\nabla\varphi_j\to0$ almost everywhere.
Formula \eqref{eq radial derivative} shows that
$|\nabla U(x)|>0$ for $x\neq0$. Therefore
$\mathbf{1}_{G_j}\to1$ almost everywhere. By continuity of the linear map
$w\mapsto\A(\nabla U)^{1/2}\nabla w$, the weak convergence in
\eqref{eq lower compact limit} implies
\begin{align*}
\A(\nabla U)^{1/2}\nabla w_j
\rightharpoonup\A(\nabla U)^{1/2}\nabla w
\quad\text{in }L^{2}(\Rn;\Rn).
\end{align*}
For every $F\in L^{2}(\Rn;\Rn)$, Cauchy-Schwarz gives
\begin{align*}
&\left|\int_{\Rn\setminus G_j}
F\cdot\A(\nabla U)^{1/2}\nabla w_j\,dx\right|\\
&\qquad\leq
\norm{\mathbf{1}_{\Rn\setminus G_j}F}_{L^{2}(\Rn;\Rn)}
\norm{\A(\nabla U)^{1/2}\nabla w_j}_{L^{2}(\Rn;\Rn)}
\longrightarrow0.
\end{align*}
Indeed, the second factor is bounded, while the first tends to zero
by dominated convergence, since $\mathbf{1}_{\Rn\setminus G_j}\to0$
almost everywhere and $|F|^2$ is integrable.
It follows that
\begin{align*}
\mathbf{1}_{G_j}\A(\nabla U)^{1/2}\nabla w_j
\rightharpoonup\A(\nabla U)^{1/2}\nabla w
\quad\text{in }L^{2}(\Rn;\Rn).
\end{align*}
Weak lower semicontinuity of the squared norm yields
\begin{align}\label{eq lower restricted semicontinuity}
\int_{\Rn}\ip{\A(\nabla U)\nabla w}{\nabla w}\,dx
\leq\liminf_{j\to\infty}
\int_{G_j}\ip{\A(\nabla U)\nabla w_j}{\nabla w_j}\,dx.
\end{align}
Combining \eqref{eq lower normalized estimate} and
\eqref{eq lower restricted semicontinuity}, we obtain
\begin{align*}
(1-\vartheta)
\int_{\Rn}\ip{\A(\nabla U)\nabla w}{\nabla w}\,dx
\leq(1+\vartheta)(q-1)S^p.
\end{align*}
On the other hand, $w\perp T_U\M$, so
\eqref{eq lower spectral gap} and
\eqref{eq lower limit normalization} imply
\begin{align*}
\int_{\Rn}\ip{\A(\nabla U)\nabla w}{\nabla w}\,dx
\geq\Lambda\int_{\Rn}U^{q-2}w^2\,dx=\Lambda.
\end{align*}
Consequently,
\begin{align*}
(1-\vartheta)\Lambda\leq(1+\vartheta)(q-1)S^p,
\end{align*}
which contradicts \eqref{eq lower theta}.
Therefore, $\cloc\geq\cdg$. Together with \eqref{eq local upper bound}, we conclude that
\begin{align*}
\cloc=\cdg=(p-1)(1+r_0)^{2-p}
\end{align*}
and the proof is complete.
\end{proof}

\medskip
\noindent\textbf{Use of AI}
\par\smallskip
\noindent AI tools were used to assist in the development and verification of mathematical arguments and in the preparation of the manuscript. The principal mathematical ideas originated from the authors. All mathematical results and proofs have been independently verified by the authors, who take full responsibility for the content of the manuscript.

\bibliographystyle{alpha}
\bibliography{references}

\end{document}